\documentclass[12pt]{amsart}
\usepackage{Banach_stability_dichotomy}

\title[Two games, two dichotomies]{Two games, two dichotomies:\\ stability and independence in Banach spaces}
\author{Jos\'e Iovino}
\address{Department of Mathematics, The University of Texas at San
Antonio, One UTSA Circle, San Antonio, TX 78249, USA}
\email{jose.iovino@utsa.edu}
\thanks{This version: January 2, 2027. The most recent version of this paper is available at \url{https://utsa-quantum-math.github.io/resources/two-games-two-dichotomies/}; it may supersede the version deposited on arXiv.}
\date{January 2, 2027}
\subjclass[2020]{46B20; 46B45, 26A21, 91A44, 03C45}
\keywords{Stable Banach spaces, independence property, functions of the first Baire class, topological games, Krivine--Maurey theorem, ladders, block subspaces, dichotomies}

\begin{document}

\begin{abstract}
We characterize stability and independence in separable Banach spaces by two games in which Player~II tries to determine the value of a type action at the limit of the moves of Player~I.
In the commitment game the announcements of Player~II are binding intervals; winning it for every action detects continuity of the type actions and characterizes stability.
In the revision game the announcements may be revised, and at tolerance zero the game is Kiss's game; winning it for every action detects Baire class one and characterizes the absence of an independent sequence of positive gap.
In Tsirelson's space Player~II wins the revision game for every action, and Player~I wins the commitment game for some action.
An infinite ladder of gap $\delta$ places some action at uniform distance at least $\delta/2$ from every polynomial in finitely many norms, and gives Player~I a winning strategy at every tolerance below $\delta$.
An independent sequence of gap $\delta$ gives Player~I a winning strategy at every tolerance below $\delta/2$, and yields $2^{\mathfrak{c}}$ distinct actions.
A common gap for parameter-free ladders in every block subspace excludes, with a quantitative margin, infinite-dimensional subspaces close to stable spaces.
In the absence of a stable block subspace, one can pass to a block subspace all of whose block subspaces carry ladders of one common gap with one common parameter.
\end{abstract}

\maketitle
\tableofcontents

\section{Introduction}\label{sec:introduction}

We characterize stability and independence in separable Banach spaces by two games on actions of types.
In both games Player~I moves toward a limit in the compact space of types, while Player~II tries to determine the value of a fixed action at that limit.
In the \emph{commitment game} Player~II must honor every earlier interval announcement, and Player~II wins it for every action exactly when the space is stable (\cref{thm:sw}).
In the \emph{revision game} Player~II may revise the announced values, which at tolerance zero must converge to the value at the limit, and Player~II wins it for every action exactly when the space has no independent sequence of positive gap (\cref{thm:second}).
Tsirelson's space separates the two games: Player~I wins the commitment game for some action, and Player~II wins the revision game for every action, as we explain after \cref{thm:second}.
The norm configurations behind the two dichotomies also give explicit tolerances for the winning strategies.

Krivine and Maurey called a separable Banach space $X$ \emph{stable} when, for all bounded sequences $(x_m)_{m\in\NN}$ and $(y_n)_{n\in\NN}$ of vectors of $X$ and all ultrafilters $\mathcal{U}$ and $\mathcal{V}$ on $\NN$,
\[
  \lim_{m,\mathcal{U}}\lim_{n,\mathcal{V}}\nrm{x_m+y_n}=\lim_{n,\mathcal{V}}\lim_{m,\mathcal{U}}\nrm{x_m+y_n},
\]
where $\lim_{m,\mathcal{U}}$ denotes the limit along $\mathcal{U}$, which exists because the sequences are bounded; they proved that every infinite-dimensional stable space contains some $\ell_p$, $1\le p<\infty$, almost isometrically~\cite{Krivine-Maurey:1981}.
The spaces $\ell_p$ and $L_p$, $1\le p<\infty$, are stable; the space $c_0$ is not, and Tsirelson's space, which contains no $\ell_p$ and no $c_0$~\cite{Tsirelson:1974,Figiel-Johnson:1974}, has no infinite-dimensional stable subspace at all.
Throughout the paper, \emph{Tsirelson's space} means the Tsirelson space of Figiel--Johnson~\cite{Figiel-Johnson:1974}, whose norm is given by the implicit equation $\nrm{x}=\max\bigl\{\nrm{x}_\infty,\frac12\sup\sum_{k=1}^n\nrm{E_kx}\bigr\}$, the supremum over $n$ and sets $n\le E_1<\dots<E_n$; it is the dual of Tsirelson's original space, and it is the space to which the results of Odell and Khanaki cited below apply.
The definition of Krivine and Maurey is a symmetry, the agreement of two iterated limits, and a symmetry by itself does not measure the distance of a space from stability.
Grothendieck's double limit criterion~\cite{Grothendieck:1952} turns the symmetry into the continuity of types~\cite{Iovino:2014a}, but continuity, like symmetry, is a single condition, and the criterion does not reach the weaker tameness that lies below stability.
That weaker tameness is the subject of Rosenthal's $\ell_1$ theorem and of the Bourgain--Fremlin--Talagrand theorem on pointwise compact sets of Baire measurable functions~\cite{Rosenthal:1974,Rosenthal:1977,Bourgain-Fremlin-Talagrand:1978}, which concern sequences of continuous functions on a compact metrizable space.
The two games of this paper bring both levels to the norm: the alternatives of these theorems acquire obstructions written in the norm, margins that a winning strategy makes explicit, and consequences for the geometry of subspaces.

A \emph{type} of a separable space $Y$ is a function $\tau(y)=\lim_{i,\mathcal{U}}\nrm{x_i+y}$ on $Y$, for a bounded sequence $(x_i)$ in $Y$ and an ultrafilter $\mathcal{U}$, as in the work of Krivine and Maurey.
The types given by sequences in the unit ball $B_Y$ form a compact metrizable space $K_Y$ for pointwise convergence on $Y$, and a type $\tau$ acts on $K_Y$ by $\tau(\sigma)=\lim_{i,\mathcal{U}}\sigma(x_i)$.
The sequence and ultrafilter determine the action. In a stable space the type alone suffices.
In the statements below, a quantifier over type actions ranges over the functions obtained from all such representations.

In the games for a bounded function $f$ on $K_Y$, Player~I moves through $K_Y$ by steps that shrink geometrically, toward a limit $\sigma$.
In the commitment game Player~II announces nested closed intervals and must trap $f(\sigma)$ in intervals whose lengths tend to $0$;
in the revision game Player~II announces real numbers and, at tolerance zero, needs only that the numbers converge to $f(\sigma)$.
Both games admit a \emph{tolerance} $\eta\ge0$, which relaxes the final requirement on Player~II by $\eta$ (\cref{def:games}).

The two obstructions are configurations of vectors.
An \emph{infinite ladder of gap $\delta$} is a pair of sequences $(x_i)$ and $(y_j)$ in $B_Y$ such that, for some number $r$,
\[
  \nrm{x_i+y_j}\le r\quad\text{if }i\le j,
  \qquad
  \nrm{x_i+y_j}\ge r+\delta\quad\text{if }i>j.
\]
A sequence $(x_i)$ in $B_Y$ is \emph{independent with gap $\delta$} if there is a number $r$ such that, for all disjoint finite sets $A,B\subseteq\NN$, some $y\in B_Y$ satisfies
\[
  \nrm{x_i+y}\le r\quad\text{for }i\in A,
  \qquad
  \nrm{x_i+y}\ge r+\delta\quad\text{for }i\in B.
\]
Against the first $m$ vectors $x_1,\dots,x_m$, the vectors $y_j$ of a ladder realize only $m$ patterns of small and large values, given by nonempty initial segments, while the vectors $y$ of an independent sequence realize all $2^m$ patterns.

The first dichotomy also has an analytic face.
A \emph{norm polynomial} is a function $\sigma\mapsto P(\sigma(a_1),\dots,\sigma(a_n))$ on $K_Y$, for vectors $a_1,\dots,a_n$ of $Y$ and a real polynomial $P$; at a vector $y$ of $B_Y$, regarded as the type $\nrm{y+\cdot}$, the norm polynomial computes $P(\nrm{y+a_1},\dots,\nrm{y+a_n})$ from finitely many measurements, the distances from $y$ to the points $-a_1,\dots,-a_n$, by one algebraic formula.
By the lattice form of the Stone--Weierstrass theorem, maxima and minima of affine combinations of the measurements may replace the polynomials.

\begin{mainthm}[the first dichotomy]\label{thm:sw}
  For a separable Banach space $Y$, the following are equivalent:
  \begin{enumerate}[label=\textup{(\roman*)}]
  \item
    the space $Y$ is stable;
  \item
    every type of $Y$ acts on $K_Y$ as a uniform limit of norm polynomials;
  \item
    Player~II has a winning strategy in the commitment game for every type of $Y$ acting on $K_Y$.
  \end{enumerate}
  If $Y$ carries an infinite ladder of gap $\delta$, then some type of $Y$ acts on $K_Y$ at uniform distance at least $\delta/2$ from every norm polynomial, and for that type and every $\eta<\delta$, Player~I has a winning strategy in the commitment game with tolerance $\eta$.
\end{mainthm}

The equivalence of~(i) with the continuity of every type on $K_Y$ is Grothendieck's criterion~\cite{Grothendieck:1952,Iovino:2014a}, and~(ii) restates that continuity through the Stone--Weierstrass theorem; the commitment game, the margins and the identification of the obstruction with a winning strategy are new.

\begin{mainthm}[the second dichotomy]\label{thm:second}
  For a separable Banach space $Y$, the following are equivalent:
  \begin{enumerate}[label=\textup{(\roman*)}]
  \item
    every type of $Y$ acts on $K_Y$ as a function of the first Baire class;
  \item
    Player~II has a winning strategy in the revision game for every type of $Y$ acting on $K_Y$;
  \item
    the space $Y$ carries no independent sequence of positive gap.
  \end{enumerate}
  If $Y$ carries an independent sequence of gap $\delta$, then for some type of $Y$ and every $\eta<\delta/2$, Player~I has a winning strategy in the revision game with tolerance $\eta$, and the types of $Y$ act on $K_Y$ as $2^{\mathfrak{c}}$ distinct functions;
  otherwise the types act as at most $\mathfrak{c}$ distinct functions.
\end{mainthm}

The equivalence of~(i) and~(iii) is the Banach space form of Simon's description of dependent formulas by Rosenthal compacta~\cite{Simon:2015a}, in the local form for a single model given by Khanaki and Pillay, who also count the coheirs when dependence fails~\cite{Khanaki-Pillay:2018}.
What is new here is the strategy of Player~I extracted from an independent sequence, with a tolerance controlled by the gap, and the formulation of both alternatives in the norm.

The key observation is that both games make sense for a single bounded function on a compact metric space, where each game, at tolerance zero, is determined and decides a classical property (\cref{prop:games}).
Player~II wins the commitment game exactly when the function is continuous, and wins it with tolerance $\eta$ exactly when the oscillation of the function is at most $\eta$ everywhere.
At tolerance zero the revision game is the game of Kiss, who proved that Player~II wins exactly when the function is of the first Baire class and that the game is determined~\cite{Kiss:2020}.
The distinction between the two games rests on whether earlier announcements bind later ones.
A ladder produces an action that is small at the limit $\sigma$ of the vectors $y_j$ and larger by at least the gap at each $y_j$.
If Player~II commits to an interval shorter than the gap, Player~I stays at $\sigma$ when the interval misses its value and otherwise moves to a nearby $y_j$ whose value lies outside the interval.
An independent sequence gives a continuous surjection from a closed set of types onto the Cantor set. On a minimal closed set that still maps onto the Cantor set, Player~I waits at a type with a small value until Player~II announces a number at most the midpoint $r+\delta/2$ of the two ranges, then moves to a nearby type with a large value and waits until Player~II announces a number at least the midpoint, and so on.
If Player~I waits forever, the error stays above $\delta/2$; if Player~I moves infinitely often, then infinitely many announcements lie on the side of the midpoint opposite to the value at the limit, at distance at least $\delta/2$ from it.

A stable space carries no independent sequence of positive gap, since continuous functions are of the first Baire class.
The space $c_0$ is wild in both games: for disjoint finite sets $A,B\subseteq\NN$, the vector $y=\frac12\sum_{i\in B}e_i$ satisfies $\nrm{e_i+y}=1$ for $i\notin B$ and $\nrm{e_i+y}=\frac32$ for $i\in B$; thus the unit vectors form an independent sequence of gap $\frac12$.
Tsirelson's space separates the two games: it is unstable, and it carries no independent sequence of positive gap.
Indeed, Odell proved that the types of the Tsirelson space of Figiel--Johnson are strongly separable: the types given by bounded sequences form a separable set for uniform convergence on bounded sets~\cite{Odell:1983}.
An independent sequence $(x_i)$ of gap $\delta$ would give, for each set $Z\subseteq\NN$, a type $\sigma_Z\in K_Y$ with $\sigma_Z(x_i)\le r$ for $i\in Z$ and $\sigma_Z(x_i)\ge r+\delta$ for $i\notin Z$, as in the proof of \cref{thm:second}; distinct sets give types at uniform distance at least $\delta$ on $B_Y$, and $2^{\aleph_0}$ such types contradict separability.
Khanaki observed this consequence of Odell's theorem for the Tsirelson space of Figiel--Johnson~\cite{Khanaki:2021}.

Compactness of $K_Y$ enters the first dichotomy through Grothendieck's criterion, and a third game allows the first factor in Namioka's theorem on separately continuous functions to be a noncompact set of types, while the second factor remains the compact space $K_Y$.
Namioka's theorem on separately continuous functions~\cite{Namioka:1974}, in the form that Christensen and Saint-Raymond gave it, with a topological game in place of compactness~\cite{Christensen:1981,SaintRaymond:1983}, yields a uniform statement: in a stable space, at the points of a dense $G_\delta$ subset of any set of types on which one player of the game has no winning strategy, closeness of types at finitely many vectors forces closeness of their actions uniformly on $K_Y$ (\cref{prop:namioka}).

The games decide the regularity of the types of one space; among block subspaces, a single positive gap for infinite ladders gives a uniform geometric obstruction.
When the same gap occurs without parameters in every block subspace, the obstruction reaches every infinite-dimensional subspace and excludes sufficiently small distortions of stable spaces (\cref{thm:exclusion}), and this consequence motivates the following dichotomy problem.

\begin{question}[the dichotomy problem]\label{q:dichotomy}
  Does every Banach space with a basis have a block subspace $Y$ such that either $Y$ is stable, and therefore contains some $\ell_p$ almost isometrically, or there is $\delta>0$ such that every block subspace of $Y$ carries an infinite ladder of gap $\delta$?
\end{question}

By \cref{thm:sw}, a positive answer would give a block subspace $Y$ in which either Player~II wins the commitment game for every action on every further block subspace, or Player~I wins for some action on each further block subspace at one common positive tolerance.
The wild alternative excludes, with a quantitative margin, every infinite-dimensional subspace that is close to a stable space.

\begin{mainthm}\label{thm:exclusion}
  Let $Y$ be a block subspace of a space with a basis.
  If every block subspace of $Y$ carries a parameter-free infinite ladder of gap $\delta$, then no infinite-dimensional subspace of $Y$ is $(1+\varepsilon)$-isomorphic to a stable space when $\varepsilon\ge0$ and $2\varepsilon<(1+\varepsilon)\delta$, in particular when $\varepsilon<\delta/2$; hence $Y$ contains no $\ell_p$, $1\le p<\infty$, almost isometrically.
\end{mainthm}

A stabilization argument yields a uniform obstruction with a \emph{parameter}, a fixed vector $c$ added inside the norm, $\nrm{x_i+y_j+c}$ (\cref{def:ladder}).
If there is no stable block subspace, there are a further block subspace, a positive gap and a single parameter, all fixed before the block subspaces are considered, such that every block subspace carries an infinite ladder of this gap with this parameter.

\begin{mainthm}\label{thm:confined}
  Let $X$ be a Banach space with a basis.
  Then either $X$ has a stable block subspace, or there are a block subspace $Y$, a vector $c\in X$ with $\nrm{c}\le2$ and $\delta>0$ such that every block subspace of $Y$ carries an infinite ladder of gap $\delta$ with the parameter $c$.
\end{mainthm}

The parameter arises when the first vectors of a block basis are discarded: the discarded parts of the vectors of a ladder converge in a finite-dimensional space and are frozen into a single vector (\cref{lem:head}).
Confining these parameters to one finite-dimensional space, and then fixing a single one of them by compactness, an observation due to the referee, yields the uniform stabilization theorem.
The distinction between parameters inside and outside a subspace has geometric content: in a suitably normed space $Z\oplus\RR$, with $Z$ a Hilbert space, the stable subspace $Z$ carries an infinite ladder of a fixed gap when a parameter from the extra dimension is allowed (\cref{exa:hilbert}).
Ladders with parameters therefore do not certify instability, whereas \cref{thm:exclusion} uses a hereditary gap without parameters.
The dichotomy problem asks whether the single parameter in \cref{thm:confined} can be taken to be $0$.
Tsirelson's space is the natural first test, and an arbitrarily distortable space, such as the space of Schlumprecht, is the natural place to look for a counterexample.
Infinite ladders, and not long finite ladders, matter here: the stable space $(\bigoplus_n\ell_\infty^n)_{\ell_2}$ carries finite ladders of gap $1$ of every length, and finite ladders of one fixed positive gap and every finite length measure instead the failure of superstability, the stability of every ultrapower (\cref{exa:E}).

\subsection*{Organization of the paper}
The commitment and revision games for a function on a compact metric space, and the determinacy of both games, occupy \cref{sec:games}.
The first dichotomy, \cref{thm:sw}, is proved in \cref{sec:sw}, and the second, \cref{thm:second}, in \cref{sec:independence}.
The game of Christensen and Saint-Raymond is applied to the types of a stable space in \cref{sec:christensen}.
Infinite ladders among block subspaces are studied in \cref{sec:ladders}, where \cref{thm:exclusion,thm:confined} are proved, and the questions that remain, together with both dichotomies in the language of model theory, close the paper in \cref{sec:questions}.

\section{Two games decide continuity and the first Baire class}\label{sec:games}

The commitment and revision games of the Introduction concern a single function on a compact metric space, and in this generality each game, at tolerance zero, is determined and decides a classical property of the function.
Throughout the section $K$ is a compact metric space with metric $d$, $B(\sigma,\rho)$ is the open ball of radius $\rho$ about $\sigma$, and $f\colon K\to\RR$ is a bounded function.
The \emph{oscillation} of $f$ at a point $\sigma$ is $\operatorname{osc}_f(\sigma)=\inf_{\rho>0}\operatorname{diam}f(B(\sigma,\rho))$, and $f$ is continuous at $\sigma$ exactly when $\operatorname{osc}_f(\sigma)=0$.

\begin{definition}\label{def:games}
  Let $\eta\ge0$.
  In each of the following games, Player~I plays points $\sigma_0,\sigma_1,\dots$ of $K$ with $d(\sigma_n,\sigma_{n+1})\le2^{-n}$ for every $n$, and Player~II answers each move of Player~I.
  The points of Player~I form a Cauchy sequence, with limit a point $\sigma$ of $K$ such that $d(\sigma_n,\sigma)\le2^{1-n}$ for every $n$.
  \begin{enumerate}[label=\textup{(\arabic*)}]
  \item
    In the \emph{commitment game} $\mathcal{C}(f,\eta)$, Player~II plays closed bounded intervals $J_0\supseteq J_1\supseteq\cdots$, and Player~II wins if $f(\sigma)\in\bigcap_nJ_n$ and the lengths $|J_n|$ satisfy $\lim_n|J_n|\le\eta$.
  \item
    In the \emph{revision game} $\mathcal{R}(f,\eta)$, Player~II plays real numbers $r_0,r_1,\dots$, and Player~II wins if $\limsup_n|r_n-f(\sigma)|\le\eta$.
  \end{enumerate}
  The number $\eta$ is the \emph{tolerance}, and $\mathcal{C}(f)$ and $\mathcal{R}(f)$ are the games with tolerance $0$.
\end{definition}

An interval announced in the commitment game binds Player~II for the rest of the play, while a number announced in the revision game can be withdrawn at the next move, provided that the announcements eventually settle near $f(\sigma)$.

\begin{proposition}\label{prop:games}
  Let $\eta\ge0$.
  \begin{enumerate}[label=\textup{(\alph*)}]
  \item
    If $\operatorname{osc}_f(\sigma)>\eta$ for some $\sigma\in K$, then Player~I has a winning strategy in $\mathcal{C}(f,\eta)$;
    if $\operatorname{osc}_f(\sigma)\le\eta$ for every $\sigma\in K$, then Player~II has a winning strategy in $\mathcal{C}(f,\eta)$.
    Player~II has a winning strategy in $\mathcal{C}(f)$ if $f$ is continuous, and Player~I has one otherwise.
  \item
    If there are a nonempty closed set $F\subseteq K$ and real numbers $a<b$ with $b-a>4\eta$ such that $F\cap\{f\le a\}$ and $F\cap\{f\ge b\}$ are both dense in $F$, then Player~I has a winning strategy in $\mathcal{R}(f,\eta)$.
    Player~II has a winning strategy in $\mathcal{R}(f)$ if $f$ is of the first Baire class, and Player~I has one otherwise.
  \end{enumerate}
\end{proposition}

The second assertion of~(b) is the theorem of Kiss~\cite{Kiss:2020}: at tolerance zero the revision game is his game, and we include the proof to make the margins of the tolerant games explicit.

\begin{proof}
  (a) Suppose that $\operatorname{osc}_f(\sigma)>\eta'>\eta$.
  Player~I plays $\sigma$ until Player~II plays an interval $J_n$ with $|J_n|<\eta'$, and Player~I plays $\sigma$ forever if no such interval comes, or if $f(\sigma)\notin J_n$;
  in both cases Player~II loses.
  Otherwise, since $\operatorname{diam}f(B(\sigma,2^{-n}))>\eta'>|J_n|$, there is $\tau\in B(\sigma,2^{-n})$ with $f(\tau)\notin J_n$, and Player~I plays $\tau$ from move $n+1$ on, which is legal since $d(\sigma,\tau)<2^{-n}$;
  the limit of the play is $\tau$, and $f(\tau)\notin\bigcap_kJ_k$.

  Suppose next that $\operatorname{osc}_f\le\eta$ everywhere.
  Player~II plays $J_n=I_0\cap\dots\cap I_n$, where $I_k$ is the closed interval spanned by $f$ on the closed ball of radius $2^{1-k}$ about $\sigma_k$.
  The limit $\sigma$ lies in each of these balls, so $f(\sigma)\in J_n$ for every $n$.
  The closed ball of radius $2^{1-n}$ about $\sigma_n$ lies in $B(\sigma,2^{3-n})$; thus $|J_n|\le|I_n|\le\operatorname{diam}f(B(\sigma,2^{3-n}))$, and $\lim_n|J_n|\le\operatorname{osc}_f(\sigma)\le\eta$.

  With $\eta=0$, the two statements show that Player~II has a winning strategy in $\mathcal{C}(f)$ if $f$ is continuous, and Player~I has one otherwise.

  (b) Choose $\varepsilon>0$ with $b-a>4\eta+3\varepsilon$, and let $\alpha=a+\eta+\varepsilon$ and $\beta=b-\eta-\varepsilon$.
  Player~I plays a point $p\in F$ with $f(p)\le a$ until Player~II plays a number $r_n\le\alpha$;
  then Player~I moves to a point $q\in F$ with $f(q)\ge b$ and $d(p,q)\le2^{-n}$, which exists because $F\cap\{f\ge b\}$ is dense in $F$, and plays $q$ until Player~II plays a number $r_m\ge\beta$;
  then Player~I moves to a point of $F\cap\{f\le a\}$ within $2^{-m}$ of $q$, and so on.
  If Player~I stays at one point $p$ from some move on, then $p$ is the limit of the play; if $f(p)\le a$, the numbers $r_n$ exceed $\alpha\ge f(p)+\eta+\varepsilon$ from that move on, and if $f(p)\ge b$, the numbers fall below $\beta\le f(p)-\eta-\varepsilon$, so Player~II loses.
  If Player~I moves infinitely often, then the limit $\sigma$ of the play lies in the closed set $F$, and Player~II plays numbers at most $\alpha$ and numbers at least $\beta$ infinitely often.
  Were $|r_n-f(\sigma)|\le\eta+\varepsilon/2$ for all large $n$, then $\beta-\alpha\le2\eta+\varepsilon$, that is, $b-a\le4\eta+3\varepsilon$, which is false;
  so Player~II loses.

  Suppose that $f$ is the pointwise limit of continuous functions $g_1,g_2,\dots$, and let $\omega_k(t)=\sup\{|g_k(\sigma')-g_k(\sigma'')|:d(\sigma',\sigma'')\le t\}$ be the modulus of continuity of $g_k$, which tends to $0$ with $t$ because $g_k$ is uniformly continuous on the compact space $K$.
  Let $k(n)$ be the largest $k\le n$ with $\omega_k(2^{1-n})\le2^{-k}$, when there is one.
  The sequence $k(n)$ is defined for all large $n$, is nondecreasing, and tends to infinity, since $\omega_k(t)\xrightarrow{t\to0}0$ for every $k$.
  Player~II plays $r_n=g_{k(n)}(\sigma_n)$, and $r_n=0$ when $k(n)$ is undefined.
  Then $|r_n-g_{k(n)}(\sigma)|\le\omega_{k(n)}(2^{1-n})\le2^{-k(n)}$, and $g_{k(n)}(\sigma)\xrightarrow{n\to\infty}f(\sigma)$, and therefore $r_n\xrightarrow{n\to\infty}f(\sigma)$.

  Suppose finally that $f$ is not of the first Baire class.
  By Baire's theorem~\cite[Theorem~24.15]{Kechris:1995}, there is a nonempty closed set $F_0\subseteq K$ such that the restriction of $f$ to $F_0$ has no point of continuity.
  At every point $x$ of $F_0$ the upper and lower limits of $f$ along $F_0$ differ, and therefore there are rational numbers $a<b$ such that every neighborhood of $x$ meets both $F_0\cap\{f\le a\}$ and $F_0\cap\{f\ge b\}$.
  The set $C_{a,b}$ of such points $x$ is closed in $F_0$, and $F_0$ is the union of the countably many sets $C_{a,b}$;
  by the Baire category theorem, some $C_{a,b}$ has nonempty interior $V$ in $F_0$.
  Every nonempty open subset of $V$ meets both $F_0\cap\{f\le a\}$ and $F_0\cap\{f\ge b\}$, in points of $V$, so for the closure $F$ of $V$ both $F\cap\{f\le a\}$ and $F\cap\{f\ge b\}$ are dense in $F$, and Player~I wins $\mathcal{R}(f)$ by the first paragraph of~(b).
\end{proof}

In the next two sections the function is the action of a type on $K_Y$, and the two games become the two dichotomies.

\section{The commitment game decides stability}\label{sec:sw}

The first dichotomy joins three descriptions of stability: the symmetry of Krivine and Maurey, uniform approximation by norm polynomials, and a winning strategy for Player~II in the commitment game.
Let $Y$ be a separable Banach space.
The space $K_Y$ of types $\sigma(y)=\lim_{j,\mathcal{V}}\nrm{y_j+y}$ given by sequences $(y_j)$ in the unit ball $B_Y$ is a closed subset of the product $\prod_{y\in Y}[0,1+\nrm{y}]$, hence compact for pointwise convergence on $Y$, and the vectors $y\in B_Y$, regarded as the types $\nrm{y+\cdot}$, are dense in $K_Y$.
Since every type is $1$-Lipschitz on $Y$, convergence on a countable dense subset $\{a_k:k\in\NN\}$ of $Y$ is convergence on $Y$, and $d(\sigma,\sigma')=\sum_k2^{-k}\min\{1,|\sigma(a_k)-\sigma'(a_k)|\}$ is a metric for the topology of $K_Y$.
For $x\in Y$ the evaluation $e_x(\sigma)=\sigma(x)$ is continuous on $K_Y$, and $|e_x|\le1+\nrm{x}$.
For a type $\tau=\lim_{i,\mathcal{U}}\nrm{x_i+\cdot}$ with $(x_i)$ bounded in $Y$, the function $\tau(\sigma)=\lim_{i,\mathcal{U}}\sigma(x_i)$ on $K_Y$ is the pointwise limit along $\mathcal{U}$ of the evaluations $e_{x_i}$, and on the vectors of $B_Y$ the function coincides with the type $\tau$.

\begin{proof}[Proof of \cref{thm:sw}]
  Suppose that $Y$ is stable.
  By Grothendieck's criterion~\cite{Grothendieck:1952}, a pointwise limit of a uniformly bounded family of continuous functions on a compact space is continuous when the two iterated limits of the family agree along every sequence of points and every sequence of functions; for the evaluations $e_{x_i}$ and points $\sigma_j\in K_Y$ this is the stability of $Y$, extended from vectors to types by the separate continuity of the convolution of types of a stable space~\cite[Proposition~13.2 and Remark~13.3]{Iovino:2014a}.
  Hence every type $\tau$ is a continuous function on $K_Y$.
  The norm polynomials form an algebra of continuous functions on $K_Y$ that contains the constants and separates points, since a type is determined by its values at the vectors of $Y$; by the Stone--Weierstrass theorem, the algebra is dense in the continuous functions on $K_Y$ for the uniform norm.
  A uniform limit of continuous functions is continuous, so Player~II wins the commitment game for every type by \cref{prop:games}-(a); hence~(i) implies~(ii), and~(ii) implies~(iii).

  For the quantitative statement, let $(x_i)$ and $(y_j)$ form an infinite ladder of gap $\delta$ in $Y$, with number $r$, let $\mathcal{U}$ be a nonprincipal ultrafilter, and let $\tau=\lim_{i,\mathcal{U}}\nrm{x_i+\cdot}$ and $\sigma=\lim_{j,\mathcal{U}}\nrm{y_j+\cdot}\in K_Y$.
  At the vector $y_j$, $\tau(y_j)=\lim_{i,\mathcal{U}}\nrm{x_i+y_j}\ge r+\delta$, since only $i>j$ counts; at the limit $\sigma$, $\tau(\sigma)=\lim_{i,\mathcal{U}}\lim_{j,\mathcal{U}}\nrm{x_i+y_j}\le r$, since only $j\ge i$ counts.
  Let $Q$ be a norm polynomial with $|Q-\tau|\le\eta$ on $K_Y$.
  Since $Q$ is continuous and the vectors $y_j$ converge to $\sigma$ along $\mathcal{U}$ in $K_Y$, $Q(\sigma)=\lim_{j,\mathcal{U}}Q(y_j)\ge r+\delta-\eta$, while $Q(\sigma)\le\tau(\sigma)+\eta\le r+\eta$.
  Hence $\eta\ge\delta/2$.
  The same configuration gives Player~I the strategy of the last statement.
  Every neighborhood of $\sigma$ in $K_Y$ contains vectors $y_j$, since the vectors converge to $\sigma$ along $\mathcal{U}$, and $\tau$ takes values at least $r+\delta$ at the vectors $y_j$ and at most $r$ at $\sigma$;
  so $\operatorname{osc}_\tau(\sigma)\ge\delta$, and Player~I wins $\mathcal{C}(\tau,\eta)$ for every $\eta<\delta$ by \cref{prop:games}-(a).

  Finally, if $Y$ is not stable, then $Y$ carries an infinite ladder of some positive gap, by \cref{lem:tame} with the parameter $0$, and the last statement, with $\eta=0$, gives a type for which Player~I, and therefore not Player~II, has a winning strategy in the commitment game; hence~(iii) implies~(i).
\end{proof}

The proof locates the obstruction, and shows that the obstruction and the winning strategy of Player~I are the same object: the type $\tau$ is large on the vectors $y_j$ and small at their limit, a jump of at least $\delta$ that no continuous function, and in particular no norm polynomial, can follow within less than $\delta/2$.
Player~I exploits the jump by moving from $\sigma$ to a nearby vector $y_j$ after Player~II has committed to an interval shorter than $\delta$.

\section{The revision game decides independence}\label{sec:independence}

The second dichotomy replaces continuity by the first Baire class, and the infinite ladder by the independent sequence; the functions $e_x$ of \cref{sec:sw} are again the starting point.

\begin{proof}[Proof of \cref{thm:second}]
  By \cref{prop:games}-(b), a type acts on $K_Y$ as a function of the first Baire class if and only if Player~II wins the revision game for the type.

  Suppose that $Y$ carries no independent sequence of positive gap, and let $(x_i)$ be a bounded sequence in $Y$, and choose $R\ge1$ with $\nrm{x_i}\le R$ for every $i$.
  The evaluations $e_{x_i}(\sigma)=\sigma(x_i)$ are continuous on $K_Y$ and uniformly bounded by $R+1$.
  By Rosenthal's dichotomy~\cite{Rosenthal:1974}, either some subsequence of $(e_{x_i})$ converges pointwise on $K_Y$, or there are a subsequence $(x_{i_k})$ and numbers $r<s$ such that, for all disjoint finite sets $A,B\subseteq\NN$, some $\sigma\in K_Y$ satisfies $\sigma(x_{i_k})<r$ for $k\in A$ and $\sigma(x_{i_k})>s$ for $k\in B$.
  The second alternative is impossible: the conditions on $\sigma$ are open, the vectors of $B_Y$ are dense in $K_Y$, and a vector $y\in B_Y$ that satisfies the conditions shows, after division of the vectors $x_{i_k}$ and $y$ by $R$, that $(x_{i_k}/R)$ is independent with gap $(s-r)/R$, a contradiction.
  Hence every sequence in $\{e_x:x\in RB_Y\}$ has a pointwise convergent subsequence, and by the theorem of Rosenthal and of Bourgain, Fremlin and Talagrand~\cite{Rosenthal:1977,Bourgain-Fremlin-Talagrand:1978} the pointwise closure in $\RR^{K_Y}$ of every countable subset of $\{e_x:x\in RB_Y\}$ consists of functions of the first Baire class.
  A type given by a sequence $(x_i)$ and an ultrafilter acts as a point of the closure of $\{e_{x_i}:i\in\NN\}$, and so as a function of the first Baire class.

  Suppose now that $(x_i)$ is independent with gap $\delta$ and number $r$.
  Let $S$ be the closed set of types $\sigma\in K_Y$ such that, for every $i$, either $\sigma(x_i)\le r$ or $\sigma(x_i)\ge r+\delta$, and let $\pi(\sigma)=\{i:\sigma(x_i)\le r\}$ for $\sigma\in S$.
  The map $\pi\colon S\to2^{\NN}$ is continuous, since on $S$ the set $\{\sigma(x_i)\le r\}$ coincides with the open set $\{\sigma(x_i)<r+\delta\}$.
  The map is surjective: for $Z\subseteq\NN$, independence gives vectors $y_n\in B_Y$ with $\nrm{x_i+y_n}\le r$ for $i\in Z$, $i\le n$, and $\nrm{x_i+y_n}\ge r+\delta$ for $i\notin Z$, $i\le n$, and a cluster point $\sigma$ of the vectors $y_n$ in $K_Y$ lies in $S$ and satisfies $\pi(\sigma)=Z$.
  By Zorn's lemma and compactness, there is a closed set $F\subseteq S$ with $\pi(F)=2^{\NN}$ such that no proper closed subset of $F$ is mapped onto $2^{\NN}$.
  For a nonempty relatively open set $O\subseteq F$, the image $\pi(F\setminus O)$ is a proper closed subset of $2^{\NN}$, and therefore the set $O$ contains $\pi^{-1}(N)\cap F$ for a nonempty basic open set $N\subseteq2^{\NN}$.

  Let $\mathcal{W}$ be a nonprincipal ultrafilter on $\NN$, and let $\tau_{\mathcal{W}}$ be the action of the type given by $(x_i)$ and $\mathcal{W}$; then, for $\sigma\in S$, we have $\tau_{\mathcal{W}}(\sigma)\le r$ if $\pi(\sigma)\in\mathcal{W}$, and $\tau_{\mathcal{W}}(\sigma)\ge r+\delta$ otherwise.
  A basic open set $N$ prescribes membership for finitely many integers and therefore contains a cofinite set, which belongs to $\mathcal{W}$, and a finite set, which does not.
  Hence every nonempty relatively open subset of $F$ meets both $\{\tau_{\mathcal{W}}\le r\}$ and $\{\tau_{\mathcal{W}}\ge r+\delta\}$, and on $F$ the function $\tau_{\mathcal{W}}$ does not take any value strictly between $r$ and $r+\delta$.
  \Cref{prop:games}-(b) applies, but the two ranges give a better tolerance.
  Let $\eta<\delta/2$ and $m=r+\delta/2$.
  Player~I plays a point $p\in F$ with $\tau_{\mathcal{W}}(p)\le r$ until Player~II plays a number $r_n\le m$;
  then Player~I moves to a point $q\in F$ with $\tau_{\mathcal{W}}(q)\ge r+\delta$ and $d(p,q)\le2^{-n}$, and plays $q$ until Player~II plays a number $r_k\ge m$;
  then Player~I moves to a point of $F\cap\{\tau_{\mathcal{W}}\le r\}$ within $2^{-k}$ of $q$, and so on.
  If Player~I stays at one point from some move on, that point is the limit of the play, and every later number lies on the side of $m$ opposite to the value there, at distance more than $\delta/2$ from it.
  If Player~I moves infinitely often, the limit $\sigma$ lies in the closed set $F$, so $\tau_{\mathcal{W}}(\sigma)\le r$ or $\tau_{\mathcal{W}}(\sigma)\ge r+\delta$, and Player~II plays numbers at most $m$ and numbers at least $m$ infinitely often;
  those on the side of $m$ opposite to $\tau_{\mathcal{W}}(\sigma)$ lie at distance at least $\delta/2$ from $\tau_{\mathcal{W}}(\sigma)$.
  In both cases $\limsup_n|r_n-\tau_{\mathcal{W}}(\sigma)|\ge\delta/2>\eta$, and Player~I wins $\mathcal{R}(\tau_{\mathcal{W}},\eta)$;
  in particular $\tau_{\mathcal{W}}$ is not of the first Baire class.
  For distinct nonprincipal ultrafilters $\mathcal{W}$ and $\mathcal{W}'$, choose $Z\in\mathcal{W}\setminus\mathcal{W}'$ and $\sigma\in S$ with $\pi(\sigma)=Z$;
  then $\tau_{\mathcal{W}}(\sigma)\le r<r+\delta\le\tau_{\mathcal{W}'}(\sigma)$.
  There are $2^{\mathfrak{c}}$ nonprincipal ultrafilters on $\NN$; thus the types act as $2^{\mathfrak{c}}$ distinct functions.
  When every type acts as a function of the first Baire class, the types act as at most $\mathfrak{c}$ functions, since a function of the first Baire class on a compact metric space is the pointwise limit of a sequence of continuous functions, and there are $\mathfrak{c}$ such sequences.
\end{proof}

In the proof, Player~I moves inside the set $F$, between types on which $\tau_{\mathcal{W}}$ is small and types on which $\tau_{\mathcal{W}}$ is large; Player~II loses either by never correcting an announcement or by announcing infinitely many numbers at most $r+\delta/2$ and infinitely many at least $r+\delta/2$.

\section{A game takes the place of compactness}\label{sec:christensen}

Grothendieck's criterion concerns limits of functions of one variable.
For functions of two variables the corresponding statement is Namioka's theorem: a separately continuous function on the product of a \v{C}ech-complete space and a compact space is jointly continuous at every point of $G\times Z$, for a dense $G_\delta$ subset $G$ of the first factor and the whole compact factor $Z$~\cite{Namioka:1974}.
Christensen and Saint-Raymond replaced the hypothesis on the first factor by a topological game~\cite{Christensen:1981,SaintRaymond:1983}, and in this section the game, not compactness, determines the points at which the types of a stable space depend uniformly on the type.

\begin{definition}\label{def:sigma-game}
  Let $T$ be a topological space.
  In the \emph{$\sigma$-game} on $T$, Player~$\beta$ plays a nonempty open set $U_0\subseteq T$;
  Player~$\alpha$ answers with a nonempty open set $V_0\subseteq U_0$ and a point $p_0\in T$;
  Player~$\beta$ plays a nonempty open set $U_1\subseteq V_0$, and so on.
  Player~$\alpha$ wins if the sequence $(p_n)$ has a cluster point in $\bigcap_nV_n$.
  The space $T$ is \emph{$\beta$-unfavorable} if Player~$\beta$ has no winning strategy.
\end{definition}

In a complete metric space Player~$\alpha$ wins by answering with open balls whose radii tend to $0$, each ball with closure inside the set just played by Player~$\beta$, and with their centers as points: the intersection of the balls is a single point, and the centers converge to it.
Every Polish space is therefore $\beta$-unfavorable, and so is every $G_\delta$ subset of $K_Y$.

\begin{theorem}[Saint-Raymond~\cite{SaintRaymond:1983}]\label{thm:saint-raymond}
  Let $T$ be a $\beta$-unfavorable space, let $Z$ be a compact space, and let $\Phi\colon T\times Z\to\RR$ be separately continuous.
  Then there is a dense $G_\delta$ subset $G$ of $T$ such that $\Phi$ is jointly continuous at every point of $G\times Z$.
\end{theorem}

In a stable space every type $\sigma\in K_Y$ acts on $K_Y$ by a function $\hat\sigma$ that depends only on $\sigma$.
Indeed, if $\sigma=\lim_{j,\mathcal{V}}\nrm{y_j+\cdot}$ and $\tau=\lim_{i,\mathcal{U}}\nrm{x_i+\cdot}$ with $(x_i)$ and $(y_j)$ in $B_Y$, then by stability
\[
  \lim_{j,\mathcal{V}}\tau(y_j)=\lim_{j,\mathcal{V}}\lim_{i,\mathcal{U}}\nrm{x_i+y_j}=\lim_{i,\mathcal{U}}\lim_{j,\mathcal{V}}\nrm{x_i+y_j}=\lim_{i,\mathcal{U}}\sigma(x_i);
\]
the left side depends only on $\tau$ and the sequence that gives $\sigma$, the right side only on $\sigma$ and the sequence that gives $\tau$, and therefore the common value $\Phi(\sigma,\tau)=\hat\sigma(\tau)=\hat\tau(\sigma)$ depends only on $\sigma$ and $\tau$.

\begin{proposition}\label{prop:namioka}
  Let $Y$ be a stable separable Banach space, and let $T\subseteq K_Y$ be $\beta$-unfavorable, for instance a $G_\delta$ subset of $K_Y$.
  Then there is a dense $G_\delta$ subset $G$ of $T$ such that the map $\sigma\mapsto\hat\sigma$, from $T$ to the space of continuous functions on $K_Y$ with the uniform norm, is continuous at every point of $G$.
\end{proposition}

\begin{proof}
  The function $\Phi$ is symmetric, and $\Phi(\sigma,\cdot)=\hat\sigma$ is continuous on $K_Y$ for every $\sigma$ by \cref{thm:sw}; hence $\Phi$ is separately continuous on $T\times K_Y$.
  By \cref{thm:saint-raymond}, $\Phi$ is jointly continuous at every point of $G\times K_Y$ for a dense $G_\delta$ subset $G$ of $T$.
  Let $\sigma_0\in G$ and $\varepsilon>0$.
  For each $\tau\in K_Y$ there are open sets $O_\tau\ni\sigma_0$ in $T$ and $W_\tau\ni\tau$ in $K_Y$ with $|\Phi(\sigma,\tau')-\Phi(\sigma_0,\tau)|<\varepsilon/2$ for $\sigma\in O_\tau$ and $\tau'\in W_\tau$.
  Finitely many sets $W_{\tau_1},\dots,W_{\tau_m}$ cover $K_Y$; let $O=O_{\tau_1}\cap\dots\cap O_{\tau_m}$.
  For $\sigma\in O$ and $\tau'\in W_{\tau_k}$,
  \[
    |\hat\sigma(\tau')-\hat\sigma_0(\tau')|\le|\Phi(\sigma,\tau')-\Phi(\sigma_0,\tau_k)|+|\Phi(\sigma_0,\tau_k)-\Phi(\sigma_0,\tau')|<\varepsilon,
  \]
  so $\sup_{K_Y}|\hat\sigma-\hat\sigma_0|\le\varepsilon$ on the neighborhood $O$ of $\sigma_0$.
\end{proof}

The topology of $K_Y$ is convergence at the vectors of $Y$, one vector at a time, and by \cref{prop:namioka}, at a generic type of $T$, closeness at finitely many vectors already forces closeness of the actions at all types at once.
The proof uses stability only to make $\Phi$ defined and separately continuous on $T\times K_Y$, and does not use compactness of $T$.
The conclusion therefore holds for every $\beta$-unfavorable set $T$ of types on which $\Phi$ is defined and separately continuous, closed or not.

\section{Dichotomies among subspaces need a margin}\label{sec:ladders}

In this section we pass from one space to the block subspaces of a space: we measure infinite ladders, determine the behavior of the measure when a block basis is shortened or perturbed, and prove \cref{thm:exclusion,thm:confined}.
Throughout the section $X$ is a real Banach space with a basis of basis constant $b$, subspaces are closed and, unless they are said to be finite-dimensional, infinite-dimensional, and $\cspan{z_k:k\in I}$ is the closed linear span.

\begin{definition}\label{def:ladder}
  Let $Z$ be a subspace of $X$, let $P\subseteq X$, and let $\delta>0$.
  An \emph{infinite ladder of gap $\delta$ in $Z$, with a parameter from $P$,} consists of sequences $(x_i)_{i\in\NN}$ and $(y_j)_{j\in\NN}$ in the unit ball $B_Z$, a vector $c\in P$ with $\nrm{c}\le2$, and a real number $r$ such that, for all $i,j$,
  \[
    \nrm{x_i+y_j+c}\le r\quad\text{if }i\le j,
    \qquad
    \nrm{x_i+y_j+c}\ge r+\delta\quad\text{if }i>j.
  \]
  An \emph{infinite ladder} without further qualification has the parameter $c=0$.
  The \emph{measure of instability} of $Z$ relative to $P$ is $\wild_P(Z)=\sup\{\delta>0:Z$ carries an infinite ladder of gap $\delta$ with a parameter from $P\}$, with $\wild_P(Z)=0$ if there is no such ladder; we write $\wild_0(Z)$ for $\wild_{\{0\}}(Z)$.
\end{definition}

A subsequence of rungs $(x_{i_k},y_{i_k})_{k\in\NN}$, $i_1<i_2<\cdots$, of an infinite ladder is an infinite ladder with the same gap, parameter and number $r$.
If $Z'\subseteq Z$ and $P'\subseteq P$, then $\wild_{P'}(Z')\le\wild_P(Z)$.
The values $\nrm{x_i+y_j+c}$ lie in $[0,4]$, and therefore $\wild_P(Z)\le4$.

\begin{lemma}\label{lem:tame}
  Let $Z$ be a subspace of $X$ and let $c\in X$.
  Then $Z$ carries no infinite ladder with the parameter $c/R$ for any $R\ge1$ with $\nrm{c}\le2R$ if and only if the two iterated limits of $\nrm{x_m+y_n+c}$ agree along all bounded sequences $(x_m)$ and $(y_n)$ in $Z$ and all ultrafilters on $\NN$.
  In particular, $\wild_0(Z)=0$ if and only if $Z$ is stable.
\end{lemma}

\begin{proof}
  Suppose that $(a_i)$ and $(b_j)$ are bounded sequences in $Z$ and that $A=\lim_{i,\mathcal{U}}\lim_{j,\mathcal{V}}\alpha_{ij}$ and $B=\lim_{j,\mathcal{V}}\lim_{i,\mathcal{U}}\alpha_{ij}$ differ, where $\alpha_{ij}=\nrm{a_i+b_j+c}$.
  If $\mathcal{U}$ or $\mathcal{V}$ were principal, the two iterated limits would coincide; hence both ultrafilters are nonprincipal and all their members are infinite.
  Let $\varepsilon=|A-B|/5$, $\beta_i=\lim_{j,\mathcal{V}}\alpha_{ij}$ and $\gamma_j=\lim_{i,\mathcal{U}}\alpha_{ij}$.
  Choose indices $i_1<i_2<\cdots$ and $j_1<j_2<\cdots$ alternately: given the earlier ones, choose $i_k>i_{k-1}$ with $|\beta_{i_k}-A|<\varepsilon$ and $|\alpha_{i_kj_l}-\gamma_{j_l}|<\varepsilon$ for $l<k$, which is possible because the intersection of these finitely many sets of indices belongs to $\mathcal{U}$ and is therefore infinite;
  then choose $j_k>j_{k-1}$ with $|\gamma_{j_k}-B|<\varepsilon$ and $|\alpha_{i_lj_k}-\beta_{i_l}|<\varepsilon$ for $l\le k$, using $\mathcal{V}$.
  Then $|\alpha_{i_lj_k}-A|<2\varepsilon$ for $l\le k$ and $|\alpha_{i_kj_l}-B|<2\varepsilon$ for $l<k$.
  Let $R\ge1$ bound the norms of the $a_i$ and $b_j$, with $\nrm{c}\le2R$.
  If $A<B$, the sequences $x_k=a_{i_k}/R$ and $y_k=b_{j_k}/R$ form an infinite ladder of gap $\varepsilon/R$ with the parameter $c/R$ and the number $(A+2\varepsilon)/R$.
  If $A>B$, the sequences $x_k=b_{j_k}/R$ and $y_k=a_{i_{k+1}}/R$ form an infinite ladder of gap $\varepsilon/R$ with the parameter $c/R$ and the number $(B+2\varepsilon)/R$: since the norm $\nrm{x+y+c}$ is symmetric in $x$ and $y$, the entry $\nrm{x_k+y_l+c/R}$ is within $2\varepsilon/R$ of $B/R$ when $k\le l$ and of $A/R$ when $k>l$.

  Conversely, let $(x_i)$, $(y_j)$, $c/R$ and $r$ form an infinite ladder of gap $\delta$ in $Z$.
  For any nonprincipal ultrafilter $\mathcal{U}$ on $\NN$, the inner limit over $j$ in $\lim_{i,\mathcal{U}}\lim_{j,\mathcal{U}}\nrm{x_i+y_j+c/R}$ sees only $j\ge i$, so this iterated limit is at most $r$, while the inner limit over $i$ in the other iterated limit sees only $i>j$, and the latter is thus at least $r+\delta$; multiplying by $R$ gives sequences $(Rx_i)$ and $(Ry_j)$ along which the iterated limits of $\nrm{x+y+c}$ differ.
  The last statement is the case $c=0$.
\end{proof}

Two operations on block bases change the measure in a controlled way: discarding finitely many vectors, which creates a parameter, and perturbing the vectors slightly, which does not.

\begin{lemma}[discarding the head]\label{lem:head}
  Let $(z_k)_{k\ge1}$ be a basic sequence in $X$ with basis constant $b$, let $Y=\cspan{z_k:k\ge1}$, and for $n\ge1$ let $F_n=\operatorname{span}\{z_k:k<n\}$ and $Y_n=\cspan{z_k:k\ge n}$.
  Then, for every $n$ and every subspace $Z$ of $X$ that contains $Y_n$,
  \[
    \wild_0(Y)\le(1+b)\,\wild_{F_n}(Y_n)\le(1+b)\,\wild_{F_n}(Z).
  \]
\end{lemma}

\begin{proof}
  Let $P_n\colon Y\to F_n$ be the basis projection along $Y_n$; then $\nrm{P_n}\le b$ and $\nrm{I-P_n}\le1+b$.
  Let $(x_i)$, $(y_j)$ and $r$ form an infinite ladder of gap $\delta$ in $Y$, and let $0<\eta<\delta/4$.
  The pairs $(P_nx_i,P_ny_i)$ lie in the compact set $bB_{F_n}\times bB_{F_n}$, so some subsequence of the rungs satisfies $P_nx_i\xrightarrow{i\to\infty}f$ and $P_ny_i\xrightarrow{i\to\infty}g$ with $f,g\in bB_{F_n}$; discarding finitely many rungs, we may assume $\nrm{P_nx_i-f}\le\eta$ and $\nrm{P_ny_j-g}\le\eta$ for all $i,j$.
  Let $t_i=x_i-P_nx_i$ and $s_j=y_j-P_ny_j$, which lie in $Y_n$ and have norm at most $1+b$, and let $c=f+g\in F_n$.
  Then $|\nrm{t_i+s_j+c}-\nrm{x_i+y_j}|\le2\eta$, and therefore the vectors $t_i,s_j$ satisfy the inequalities of an infinite ladder of gap $\delta-4\eta$ with parameter $c$ and number $r+2\eta$.
  Dividing by $1+b$ gives an infinite ladder of gap $(\delta-4\eta)/(1+b)$ in $B_{Y_n}$ whose parameter $c/(1+b)$ lies in $F_n$ and has norm at most $2b/(1+b)\le2$.
  Hence $\wild_{F_n}(Y_n)\ge\delta/(1+b)$ for the gap $\delta$ of every infinite ladder in $Y$, and taking the supremum over these gaps gives the first inequality; no ladder of gap $\wild_0(Y)$ is needed.
  The second inequality holds because $\wild_{F_n}$ is monotone in the subspace.
\end{proof}

\begin{lemma}[small perturbations]\label{lem:small}
  Let $(y_k)$ be a normalized basic sequence in $X$ with basis constant at most $b$, and let $(y'_k)$ be a sequence in $X$ with $\theta=2b\sum_k\nrm{y_k-y'_k}<1$.
  Let $Z=\cspan{y_k:k\ge1}$, $Z'=\cspan{y'_k:k\ge1}$ and $\theta'=\theta/(1-\theta)$.
  Then $\wild_0(Z')\ge(\wild_0(Z)-4\theta)/(1+\theta)$ and $\wild_0(Z)\ge(\wild_0(Z')-4\theta')/(1+\theta')$.
\end{lemma}

\begin{proof}
  The coefficients of a vector $x=\sum_ka_ky_k$ satisfy $|a_k|\le2b\nrm{x}$, so the operator $T$ defined by $Ty_k=y'_k$ satisfies $\nrm{Tx-x}\le\theta\nrm{x}$ on $Z$; hence $T$ is an isomorphism of $Z$ onto $Z'$ with $\nrm{T^{-1}x'-x'}\le\theta'\nrm{x'}$ on $Z'$.
  If $\wild_0(Z)\le4\theta$, the first inequality is immediate from $\wild_0(Z')\ge0$.
  Let $(x_i)$, $(y_j)$ and $r$ form an infinite ladder of gap $\delta>4\theta$ in $Z$.
  For $u,v$ in the unit ball of $Z$, $\bigl|\nrm{Tu+Tv}-\nrm{u+v}\bigr|\le2\theta$, so the images $Tx_i$, $Ty_j$, of norm at most $1+\theta$, satisfy the inequalities of an infinite ladder of gap $\delta-4\theta$ with number $r+2\theta$; dividing by $1+\theta$ gives an infinite ladder of gap $(\delta-4\theta)/(1+\theta)$ in the unit ball of $Z'$.
  The second inequality follows in the same way from $T^{-1}$: for $u,v$ in the unit ball of $Z'$, the vectors $T^{-1}u$ and $T^{-1}v$ have norm at most $1+\theta'$ and $\bigl|\nrm{T^{-1}u+T^{-1}v}-\nrm{u+v}\bigr|\le2\theta'$; thus an infinite ladder of gap $\delta>4\theta'$ in $Z'$ gives one of gap $(\delta-4\theta')/(1+\theta')$ in $Z$.
  Only the estimate $\nrm{T^{-1}x'-x'}\le\theta'\nrm{x'}$ is used, so no normalization of $(y'_k)$ is needed.
\end{proof}

\begin{proof}[Proof of \cref{thm:exclusion}]
  Let $V$ be a subspace of $Y$ and $T\colon W\to V$ an isomorphism from a stable space $W$ with $\nrm{T}\,\nrm{T^{-1}}\le1+\varepsilon$; rescaling $T$, we may assume $\nrm{T^{-1}}=1$ and $\nrm{T}\le1+\varepsilon$, and then $\nrm{v}/(1+\varepsilon)\le\nrm{T^{-1}v}\le\nrm{v}$ for $v\in V$.
  Let $0<\theta_0<\min(1,\delta/4)$.
  By the Bessaga--Pełczyński selection principle~\cite{Lindenstrauss-Tzafriri:1977}, $V$ contains a normalized sequence $(v_k)$ for which there is a normalized block sequence $(y_k)$ of $Y$ with $\theta=2b\sum_k\nrm{v_k-y_k}<\theta_0$.
  The block subspace $\cspan{y_k:k\ge1}$ of $Y$ carries an infinite ladder of gap $\delta$, and therefore, by \cref{lem:small}, the space $V'=\cspan{v_k:k\ge1}$ carries infinite ladders of every gap below $(\delta-4\theta)/(1+\theta)$.
  Let $(x_i)$, $(y_j)$ and $r$ form one of them, of gap $\gamma$; since $\nrm{x_i+y_j}\le2$, we have $r+\gamma\le2$.
  The vectors $T^{-1}x_i$ and $T^{-1}y_j$ lie in the unit ball of the stable space $T^{-1}V'\subseteq W$, and
  \[
    \nrm{T^{-1}x_i+T^{-1}y_j}\le r\quad\text{if }i\le j,
    \qquad
    \nrm{T^{-1}x_i+T^{-1}y_j}\ge\frac{r+\gamma}{1+\varepsilon}\quad\text{if }i>j.
  \]
  Here $\frac{r+\gamma}{1+\varepsilon}-r=\frac{\gamma-\varepsilon r}{1+\varepsilon}\ge\frac{(1+\varepsilon)\gamma-2\varepsilon}{1+\varepsilon}$, which is positive when $(1+\varepsilon)\gamma>2\varepsilon$, and then the stable space $T^{-1}V'$ carries an infinite ladder of positive gap, contrary to \cref{lem:tame}.
  Hence $(1+\varepsilon)\gamma\le2\varepsilon$ for every such $\gamma$, that is, $(1+\varepsilon)(\delta-4\theta)/(1+\theta)\le2\varepsilon$; as $\theta<\theta_0$ and $\theta_0$ is arbitrary, $(1+\varepsilon)\delta\le2\varepsilon$.
  Thus no such $V$ exists when $2\varepsilon<(1+\varepsilon)\delta$, and $\varepsilon<\delta/2$ implies this inequality.
  The spaces $\ell_p$, $1\le p<\infty$, are stable~\cite{Krivine-Maurey:1981}.
\end{proof}

\begin{proof}[Proof of \cref{thm:confined}]
  We first obtain the second alternative with a parameter from a finite-dimensional space, and then fix the parameter.
  Suppose that, for every block subspace $Y$, every finite-dimensional subspace $F$ of $X$ and every $\delta>0$, some block subspace $Z$ of $Y$ carries no infinite ladder of gap $\delta$ with a parameter from $F$; for such a subspace $Z$ we have $\wild_F(Z)\le\delta$, since an infinite ladder of larger gap is also one of gap $\delta$.
  Build block subspaces $X=Z_0\supseteq Z_1\supseteq\cdots$ and finitely supported vectors $z_1,z_2,\dots$ as follows.
  At stage $n\ge1$ the vectors $z_1,\dots,z_{n-1}$ are known; let $F_n=\operatorname{span}\{z_k:k<n\}$, choose a block subspace $Z_n$ of $Z_{n-1}$ with $\wild_{F_n}(Z_n)\le1/n$, and choose a nonzero finitely supported vector $z_n\in Z_n$ whose support lies after that of $z_{n-1}$.
  The space $Y=\cspan{z_n:n\ge1}$ is a block subspace of $X$, and $(z_n)$ has basis constant at most $b$.
  For each $n$, the tail $Y_n=\cspan{z_k:k\ge n}$ lies in $Z_n$, because $z_k\in Z_k\subseteq Z_n$ for $k\ge n$, so \cref{lem:head}, applied with $Z=Z_n$, gives $\wild_0(Y)\le(1+b)\wild_{F_n}(Z_n)\le(1+b)/n$.
  The head $F_n$ is chosen before $Z_n$; thus the bound holds for every $n$.
  No supremum in the definition of $\wild$ needs to be attained, because only the inequality $\wild_{F_n}(Z_n)\le1/n$ is used.
  Hence $\wild_0(Y)=0$, and $Y$ is stable by \cref{lem:tame}.

  Suppose now that $X$ has no stable block subspace. By the preceding paragraph, there are a block subspace $Y$, a finite-dimensional subspace $F$ of $X$ and $\delta>0$ such that every block subspace of $Y$ carries an infinite ladder of gap $\delta$ with a parameter from $F$.
  The following argument, which fixes the parameter, is due to the referee.
  Since $F$ is finite-dimensional, the set of vectors of $F$ of norm at most $2$ has a finite $\rho$-net $c_1,\dots,c_m$, with $4\rho<\delta$.
  If $(x_i)$, $(y_j)$, $c$ and $r$ form an infinite ladder of gap $\delta$ and $\nrm{c-c_k}\le\rho$, then each norm $\nrm{x_i+y_j+c_k}$ differs from $\nrm{x_i+y_j+c}$ by at most $\rho$, so $(x_i)$, $(y_j)$, $c_k$ and $r+\rho$ form an infinite ladder of gap $\delta-2\rho>\delta/2$.
  Hence every block subspace of $Y$ carries an infinite ladder of gap $\delta/2$ with one of the parameters $c_1,\dots,c_m$.
  Let $Y_0=Y$, and for $k=1,\dots,m$ proceed as follows.
  If every block subspace of $Y_{k-1}$ carries an infinite ladder of gap $\delta/2$ with the parameter $c_k$, stop.
  If not, let $Y_k$ be a block subspace of $Y_{k-1}$ that carries no such ladder.
  A ladder in a subspace of $Y_k$ is also a ladder in $Y_k$; hence no block subspace of $Y_k$ carries an infinite ladder of gap $\delta/2$ with the parameter $c_k$.
  The procedure stops at some $k\le m$, since otherwise the block subspace $Y_m$ of $Y$ would carry no infinite ladder of gap $\delta/2$ with any of the parameters $c_1,\dots,c_m$.
  The block subspace $Y_{k-1}$, the vector $c_k$ and the gap $\delta/2$ satisfy the second alternative.
\end{proof}

The parameter in \cref{thm:confined} comes from the head $F_n$ of the block basis, which is chosen before the subspace $Z_n$; choosing the head first confines the parameters to one finite-dimensional space, and the compactness of its ball then allows a single parameter to be fixed.
The following example shows that an ambient parameter can produce an infinite ladder on a subspace whose own norm is Hilbertian; ladders with parameters therefore do not certify instability.

\begin{example}[one extra dimension destroys the margin]\label{exa:hilbert}
  On $X=(\ell_2\oplus\ell_2)\oplus\RR$ define
  \[
    \nrm{(u,v,t)}=\max\Bigl\{\bigl(\nrm{u}_2^2+\nrm{v}_2^2\bigr)^{1/2},\ |t|+2^{-1/2}\sup_{i>j}|u_i+v_j|\Bigr\}.
  \]
  The norm is equivalent to a Hilbert norm, and on the subspace $Z=\{t=0\}$ the norm is the Hilbert norm, since $2^{-1/2}|u_i+v_j|\le(u_i^2+v_j^2)^{1/2}$; hence $Z$ is stable.
  The vectors $x_i=(e_i,0,0)$ and $y_j=(0,e_j,0)$ lie in the unit ball, and for $c=(0,0,1)$,
  \[
    \nrm{x_i+y_j+c}=1+2^{-1/2}\quad\text{if }i\le j,
    \qquad
    \nrm{x_i+y_j+c}=1+2^{1/2}\quad\text{if }i>j,
  \]
  so $Z$ carries an infinite ladder of gap $2^{-1/2}$ with a parameter from the one-dimensional space $\RR c$, and so does every subspace of $Z$ spanned by subsequences of the two unit vector bases.
\end{example}

\begin{example}[stability, not superstability]\label{exa:E}
  The space $E=(\bigoplus_{n\ge1}\ell_\infty^n)_{\ell_2}$ is stable, since finite-dimensional spaces are stable and $\ell_2$-sums of stable spaces are stable~\cite{Krivine-Maurey:1981}.
  In the $n$-th summand, $x_i=e_i$ and $y_j=\sum_{j<k\le n}e_k$ satisfy $\nrm{x_i+y_j}=1$ for $i\le j$ and $\nrm{x_i+y_j}=2$ for $i>j$; thus $E$ carries finite ladders of gap $1$ of every length, and an ultrapower of $E$ is unstable, although $E$ carries no infinite ladder.
  Superstability fails exactly when there is one $\delta>0$ such that the space carries finite ladders of gap $\delta$ of every finite length; finite ladders of every length whose gaps tend to $0$ do not suffice.
  Such ladders measure the failure of superstability; infinite ladders measure the failure of stability, the subject of \cref{q:dichotomy}.
\end{example}

\section{Questions, and the view from model theory}\label{sec:questions}

The central question is \cref{q:dichotomy}, which asks whether the single parameter in \cref{thm:confined} can be taken to be $0$.
By \cref{exa:hilbert}, an ambient parameter alone does not witness instability, so \cref{lem:head} cannot by itself give a positive answer; how the parameter can be eliminated is the content of the question.
The parameter arises from discarding the head of a block basis, not from a failure of compactness; thus neither the games of \cref{sec:games} nor the game of \cref{sec:christensen} removes the parameter by itself.

\begin{question}\label{q:tsirelson}
  Does the Tsirelson space of Figiel--Johnson have a block subspace $Y$ and a number $\delta>0$ such that every block subspace of $Y$ carries an infinite ladder of gap $\delta$?
\end{question}

Tsirelson's space has no infinite-dimensional stable subspace, since it contains no $\ell_p$ and no $c_0$, and its norm is built from admissible families of blocks far out; a positive answer would confirm \cref{q:dichotomy} on the space where the question matters most.

\begin{question}\label{q:distortion}
  Is there a Banach space with a basis, without infinite-dimensional stable subspaces, in which every block subspace $Y$ has block subspaces of arbitrarily small positive measure of instability $\wild_0$?
\end{question}

Such a space would answer \cref{q:dichotomy} negatively; arbitrarily distortable spaces, such as the space of Schlumprecht, are the natural candidates.

\begin{question}\label{q:level-two}
  Does every Banach space with a basis have a block subspace $Y$ such that either $Y$ carries no independent sequence of positive gap, or there is $\delta>0$ such that every block subspace of $Y$ carries an independent sequence of gap $\delta$?
\end{question}

This is the analogue of the dichotomy problem for the second dichotomy, \cref{thm:second}; the stabilization argument of \cref{sec:ladders} applies to independent sequences as to ladders once the analogues of \cref{lem:head,lem:small} are proved, and with the same parameter.

\begin{remark}[Weak stability and the domain of the action]\label{q:weak}
  Argyros, Negrepontis and Zachariades call a space \emph{weakly stable} when the iterated limits in the definition of stability agree for weakly convergent sequences~\cite{Argyros-Negrepontis-Zachariades:1987}.
  Weak stability does not make the action on all of $K_Y$ independent of its representation, even for $c_0$.
  The weakly null sequence $(e_n)$ in $B_{c_0}$ gives the same type $\tau(z)=\max(\nrm{z}_\infty,1)$ along every nonprincipal ultrafilter.
  Let $S\subseteq\NN$ be infinite and coinfinite, and let $\mathbf1_S$ be its indicator sequence.
  The function $\sigma(z)=\nrm{z+\mathbf1_S}_\infty$ belongs to $K_{c_0}$: the finite truncations of $\mathbf1_S$ lie in $B_{c_0}$ and give this type pointwise.
  Yet $\sigma(e_n)=2$ for $n\in S$ and $\sigma(e_n)=1$ for $n\notin S$.
  Nonprincipal ultrafilters $\mathcal U$ and $\mathcal V$ with $S\in\mathcal U$ and $\NN\setminus S\in\mathcal V$ therefore give two actions of $\tau$ with
  \[
    \tau_{\mathcal U}(\sigma)=2,
    \qquad \tau_{\mathcal V}(\sigma)=1.
  \]
  Thus the set $T$ of types of weakly convergent sequences need not carry a well-defined function $\Phi$ on $T\times K_Y$, before any game condition is considered.
  Extending \cref{prop:namioka} to weakly stable spaces requires additional hypotheses that make this function well defined and separately continuous.
  A restriction to $T\times T$ is a different question, and the cited joint-continuity theorem would still require a compact second factor.
\end{remark}

\subsection*{The view from model theory}
An infinite ladder is an instance of the order property of model theory for the formula $\nrm{x+y}$, and stability in the sense of Krivine and Maurey is the stability of the formula in the space itself; the stability of every ultrapower is the stability of the formula in the theory of the space, which corresponds to the condition that, for every $\delta>0$, the lengths of the finite ladders of gap $\delta$ are bounded.
An independent sequence is an instance of the independence property, and condition~(iii) of \cref{thm:second} is the dependence of the formula in the space itself, the NIP in a model of Khanaki and Pillay~\cite{Khanaki-Pillay:2018}; the equivalence of~(i) and~(iii) is the Banach space form of Simon's description of dependent formulas by Rosenthal compacta~\cite{Simon:2015a}.
Stability is a symmetry, the commutation of two iterated limits, and abstract model theory has learned that symmetry need not be assumed: Kim's analysis of forking, in the form that Adler gave it~\cite{Adler:2005}, shows that in the presence of the other axioms of independence, symmetry follows from local character.
The same holds for stability of Banach spaces: a local-character condition on Morley sequences of semidefinable types, which mentions only one order of iterated limits, characterizes stability, and the commutation of the iterated limits follows from it.
This characterization, whose proof is Kim's argument, will appear separately, together with the framework it requires.

\subsection*{Acknowledgment}
I thank the referee for a careful reading of the paper, and in particular for the observation that the parameter in \cref{thm:confined} can be fixed, which is the last paragraph of its proof.

\bibliographystyle{amsalpha}
\bibliography{references}

\end{document}